\AtBeginDocument{%
   \def\MR#1{}
}
\documentclass[11pt]{amsart}
\usepackage[margin=3cm]{geometry}
\usepackage{bm}
\usepackage{amsthm,amsmath,mathtools}
\usepackage{amssymb}
\usepackage{mathrsfs}
\usepackage{hyperref,xcolor}
\usepackage[foot]{amsaddr}
\usepackage{stmaryrd,esint}
\usepackage{graphicx}

\numberwithin{equation}{section}

\newcommand{\R}{\mathbb{R}}

\newcommand{\e}{\varepsilon}

\DeclareMathOperator{\ind}{ind}

\DeclareMathOperator{\supp}{supp}

\newcommand{\Cross}{\Gamma_{\times}}

\newtheorem{thm}{Theorem}
\newtheorem*{thm*}{Theorem}
\newtheorem*{namedthm}{\namedthmname}
\newtheorem{lem}{Lemma}
\newtheorem*{lem*}{Lemma}
\newtheorem{prop}{Proposition}
\newtheorem{coro}{Corollary}
\newtheorem*{coro*}{Corollary}

\theoremstyle{definition}
\newtheorem{defi}{Definition}

\newtheorem{rmk}{Remark}

\newtheorem{pro}{Problem}

\newcounter{namedthm}


\title{Allen--Cahn flows and weak mean curvature flows from a cross on round spheres}
\author{Jingwen Chen\textsuperscript{1}, Pedro Gaspar\textsuperscript{2}}
\address{
\textsuperscript{1} Faculty of Science
University of Macau,\newline
E11, Avenida da Universidade, Taipa,
Macau}
\address{
\textsuperscript{2} Facultad de Matemáticas, Pontificia Universidad Católica de Chile\newline
Avenida Vicuña Mackenna 4860, Santiago, Chile
}
\email{jingwenchen@um.edu.mo, pedro.gaspar@uc.cl}

\begin{document}

\begin{abstract}
We study the relationship between solutions of the parabolic Allen--Cahn equation and weak mean curvature flows on round spheres with singular backward limits. On $S^n$, we construct Allen--Cahn approximations of prescribed weak mean curvature flows whose backward limit is the cross $\{x_1x_2=0\}$. Each prescribed flow is the union of a stationary equator and a shrinking sphere of latitude meeting it orthogonally. On $S^2$, we also construct Allen--Cahn flows connecting a cross solution to an equatorial solution. After suitable time translations and passage to a subsequence, we obtain an eternal Brakke flow from the cross to the equator $\{x_3=0\}$. The symmetry of this flow determines its forward limit, which is distinct from both great circles in the cross. We discuss whether this Brakke flow remains equal to the cross up to a finite time and then begins to move.
\end{abstract}

\maketitle
\pagestyle{plain}

\section{Introduction}

Given a weak mean curvature flow, can we find an Allen--Cahn approximation of this flow? A related question is which weak mean curvature flows can be constructed using the parabolic Allen--Cahn equation. For smooth compact mean curvature flows in Euclidean space on a finite time interval, Fischer--Laux--Simon \cite{FischerLauxSimon2020} proved a quantitative approximation result for well-prepared initial data. In the round sphere, the authors \cite{ChenGaspar23} and the first author \cite{Chen24,chen2026allen} constructed eternal weak mean curvature flows whose backward limits are smooth Clifford hypersurfaces.  Smoothness plays a crucial role in both arguments. The approximation result requires a smooth reference flow, while our earlier constructions rely on the smoothness of the backward limits in the Morse index, rigidity, and regularity arguments. In this paper, we study these questions for weak mean curvature flows on the round sphere $S^n$ with a singular backward limit. The backward limit we consider is the cross
\[
    \Gamma_{\times}=\{x_1x_2=0\}\subset S^n,
\]
which is the union of two orthogonal equators.

In our first result, we provide a detailed construction of Allen--Cahn approximations of prescribed weak mean curvature flows on $S^n$ formed by unions of a static equator and a shrinking sphere of latitude. Although the two components evolve by mean curvature flow, the parabolic Allen--Cahn equation is nonlinear, so their individual approximations cannot simply be added. In our second result, we construct Allen--Cahn flows in $S^2$ connecting a cross solution to an equatorial solution and use their symmetry to identify the backward and forward limits of the resulting Brakke flow.

The Allen--Cahn equation models phase transition and separation phenomena \cite{AC}. The \emph{parabolic Allen--Cahn equation} in a closed Riemannian manifold $(M^n,g)$ is the semilinear evolution PDE:
\begin{equation}\label{PAC} \tag{PAC}
    \varepsilon\,\partial_t u
    =\varepsilon\Delta_g u-\frac{1}{\varepsilon}W'(u).
\end{equation}
Here, $u\colon M\times\R\to\R$ is a scalar real-valued function on $M$, $\varepsilon>0$ is a parameter, and $W$ is a symmetric, nonnegative double-well potential with nondegenerate wells at $\pm1$. A typical example is $W(u)=(1-u^2)^2/4$. The motion of the diffuse transition region, where $u$ remains bounded away from the minima of $W$, has been studied by several authors. They established convergence to mean curvature flow as $\varepsilon\to0$ in different settings and formulations; see \cite{BronsardKohn,Chen,EvansSonerSouganidis,MottoniSchatzman,RSK,Soner97I} and the references therein. The \emph{level-set formulation} of generalized mean curvature flow was developed in \cite{ChenGigaGoto,EvansSpruck}. Convergence to measure-theoretic solutions of mean curvature flow, in the sense of Brakke \cite{Brakke}, was studied by Ilmanen
\cite{Ilmanen} and Soner \cite{Soner97I}, with further results by
Tonegawa \cite{T03}, Mizuno--Tonegawa \cite{MizunoTonegawa},
Pisante--Punzo \cite{PP}, and Sato \cite{Sato}.

In the stationary regime, solutions to the \emph{elliptic Allen--Cahn equation}
\begin{equation}\label{AC}\tag{AC}
    \Delta_g u-\frac{1}{\varepsilon^2}W'(u)=0
\end{equation}
are closely related to minimal hypersurfaces. This relationship was studied by Gurtin \cite{Gurtin}, Modica--Mortola \cite{MM}, Kohn--Sternberg \cite{KS}, Padilla--Tonegawa \cite{PadTonStable}, Hutchinson--Tonegawa \cite{HT}, and Tonegawa--Wickramasekera \cite{TW}, among many others. In particular, under suitable uniform bounds, the normalized energy measures of solutions to \eqref{AC} converge along a subsequence to the weight measure of a stationary integral varifold \cite{HT}; its support is called the \emph{limit interface}. These results have led to constructions of minimal hypersurfaces using the Allen--Cahn equation. Guaraco \cite{Guaraco} constructed minimal hypersurfaces in closed manifolds using classical variational techniques and the convergence and regularity results of \cite{TW,Wickramasekera}, as an alternative to the Almgren--Pitts min-max approach \cite{Pitts}. Further applications to minimal hypersurfaces and geodesics can be found in \cite{ChodoshMantoulidis20,ChodoshMantoulidis23}.

A central question in the study of the elliptic Allen--Cahn equation is whether a given minimal hypersurface can be obtained as a limit interface. Pacard and Ritor\'e \cite{PacardRitore} answered this question positively for nondegenerate separating minimal hypersurfaces. On the other hand, Mantoulidis \cite{mantoulidis2022double} and the authors \cite{ChenGasparnondegenerate} gave examples of degenerate minimal hypersurfaces that cannot be obtained as Allen--Cahn limit interfaces. In the Euclidean setting, del Pino--Kowalczyk--Wei \cite{dPKW} constructed a counterexample to a conjecture of De Giorgi on monotone, entire solutions of \eqref{AC} in $\R^N$, for $N\geq 9$, using Allen--Cahn approximations of the nontrivial entire minimal graphs that Bombieri--De Giorgi--Giusti \cite{BDGG} constructed. In low dimensions, a classical result by Dang--Fife--Peletier \cite{DFP} provides a variational construction of solutions in $\R^2$ which vanish precisely along $\{x_1x_2=0\}$. Our first question can be seen as a parabolic counterpart of the latter example.

There are also numerous classification results for ancient smooth curve shortening flows; see, for example, \cite{Daskalopoulos10,Wang11,Bourni20,choi2026classification} in Euclidean space and \cite{Bryan16,choimantoulidis22} on a round $2$-sphere. These results assume that the flow is smooth for all negative times. In contrast, much less is known about ancient weak curve shortening flows. 

For the first question, there are known smooth ancient mean curvature flows given by shrinking spheres of latitude whose backward limits are equators. The union of two such flows, or of one such flow and a static equator, gives a weak mean curvature flow in the varifold sense. If their backward equators are orthogonal, the backward limit is the cross. In our first result, we construct Allen--Cahn approximations of the union of a shrinking sphere of latitude and a static equator:

\begin{thm}\label{thm1} \label{thm:prescribed-flows} For all $n \geq 2$,
there are eternal solutions of \eqref{PAC} in the round sphere $S^n$ whose (weak, measure theoretic) limit interfaces, as $\e \to 0 ^+$, are the union of a stationary equator and a shrinking sphere of latitude meeting it orthogonally. Moreover, for sufficiently small $\e>0$, these \eqref{PAC} solutions are either odd or even with respect to the isometries of $S^n$ that keep this weak solution of the mean curvature flow invariant. 
\end{thm}

\begin{figure}[htbp]
  \centering
  \includegraphics[width=0.746\linewidth]{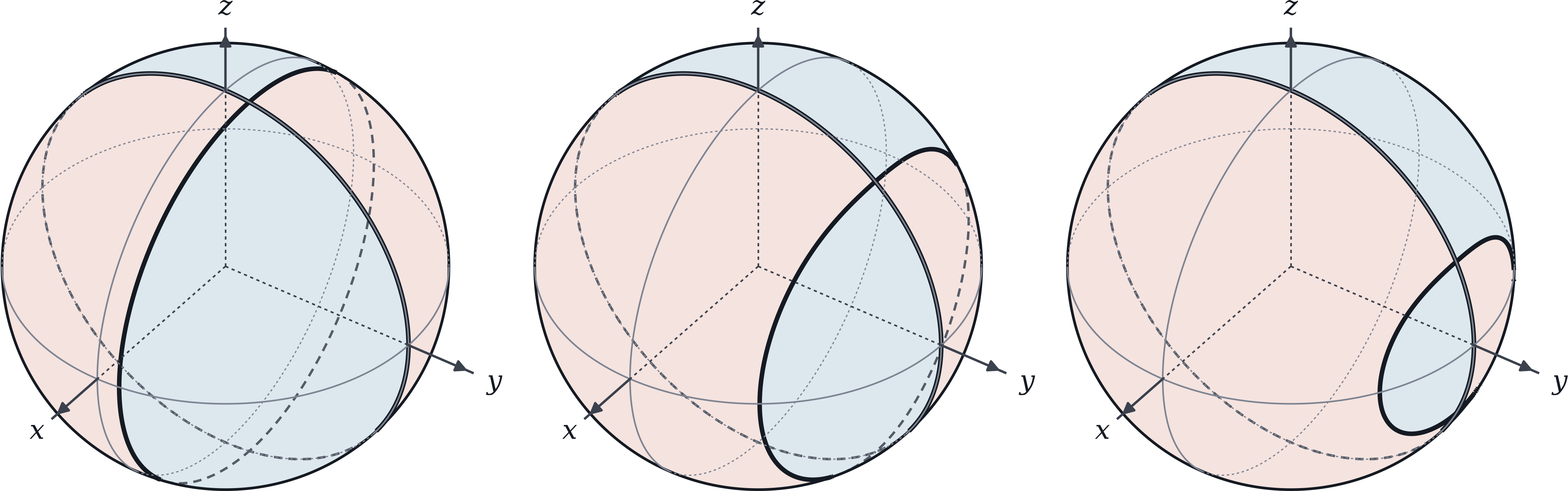}
  \caption{Allen--Cahn approximation of a stationary equator and a shrinking sphere of latitude}
  \label{fig:ac-slide}
\end{figure}

For the second question, we construct Allen--Cahn flows on $S^2=\{x^2+y^2+z^2=1\}$ from a cross solution, namely a sign-changing solution $u_\e^\times$ of \eqref{AC} having a pair of orthogonal great circles as its zero set, to an equatorial solution, which vanishes precisely along a great circle. We use an eigenfunction of $-\mathcal L_{\e,u_\e^\times}$ with negative eigenvalue, chosen to be positive on the upper hemisphere and negative on the lower hemisphere. After suitable time translations and passage to a subsequence as $\e\to0$, we obtain an eternal Brakke flow. The main difficulty is that we do not have a classification of Allen--Cahn solutions whose energies converge to twice the limiting energy of an equatorial solution. We note that, to the best of our knowledge, the uniqueness of the Allen--Cahn approximation of singular stationary varifolds, such as the union of two geodesic circles, is not known in general (see \cite{guaraco2019multiplicity} for a uniqueness result in the smooth case). It is also unclear how the energy of the cross solution compares with that of an Allen--Cahn approximation of the equator with multiplicity two. We discuss this comparison in Remark~\ref{energycomparsion}. Another open question is whether the union of two distinct nonorthogonal great circles can arise as the limiting interface of solutions to \eqref{AC}.

\begin{figure}[htbp]
  \centering
  \includegraphics[width=\linewidth]{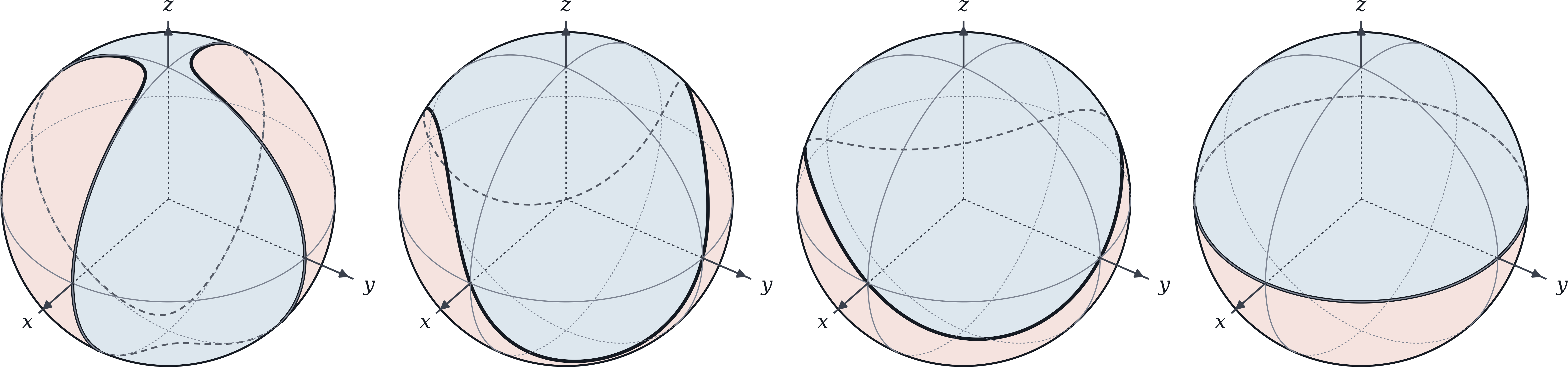}
  \caption{Brakke flow connecting the cross to the circle $\{z=0\}$}
  \label{fig:ac-open-opposite}
\end{figure}

The cross $\Gamma_{\times}=\{xy=0\}$ consists of two orthogonal great circles. Although it is stationary, breaking its two crossings in opposite directions can decrease length and produce a simple closed curve, as illustrated in Figure~\ref{fig:ac-open-opposite}. With the symmetry we impose, this curve divides $S^2$ into two regions of equal area. Gage \cite{gage90} and Grayson \cite{grayson89} showed that such a curve converges under curve shortening flow to a great circle. In general, it is difficult to determine which great circle arises. The backward and forward limits of our Brakke flow are stationary integral varifolds, and the symmetry allows us to identify them as the cross $\Gamma_{\times}$ of mass $4\pi$ and the equator $\{z=0\}$ of mass $2\pi$, respectively. 

\begin{thm}\label{thm:cross-equator}
For sufficiently small $\e>0$, there exist eternal solutions $U_\e(x,t)$ of \eqref{PAC} on the round $2$-sphere such that, as $t \to -\infty$ and as $t \to +\infty$, they converge to the Allen--Cahn approximation $u_\e^\times$ of $\Gamma_\times = \{xy=0\}\cap S^2$ and to the Allen--Cahn approximation $u_{\e,z}$ of $\{z=0\} \cap S^2$, respectively. Moreover, there are suitable time translations and sequences $\e_i \to 0$ for which the limit interface associated to $U_{\e_i}(x,t+t_i)$ is an eternal Brakke flow connecting $\Gamma_\times$ to the geodesic $\{z=0\}\cap S^2$.
\end{thm}

Our construction was motivated by the local geometry of the cross near its two isolated singular points, the north and south poles. For $n\geq3$, the singular set $\{x_1=x_2=0\}\cap S^n$ is a connected $(n-2)$-sphere, so this way of breaking the cross does not extend directly to higher dimensions. 

By choosing suitable $\varepsilon$-dependent time translations, we can obtain static limits from the Allen--Cahn flows. We therefore ask whether other time translations can produce a limit that is nonstationary for arbitrarily negative times, or whether every nonstatic limit remains equal to the cross until some finite time and then begins to move. We refer to the latter behavior as \emph{static then flow}.

In our previous constructions \cite{ChenGaspar23,Chen24,chen2026allen}, the smoothness and multiplicity one of the backward limits rule out such \emph{static then flow} behavior by regularity and uniqueness. Indeed, if a limiting flow agrees with its smooth minimal backward limit up to a finite time, it must remain stationary thereafter. For singular backward limits, this raises the following question.

\begin{pro}
Fix a potential and two stationary integral varifolds $V^-$ and $V^+$, with $V^-$ singular. Consider a family of Allen--Cahn flows $u_\varepsilon$ connecting stationary solutions $u_\varepsilon^-$ and $u_\varepsilon^+$ as $t\to-\infty$ and $t\to+\infty$, respectively, whose varifold limits as $\varepsilon\to0$ are $V^-$ and $V^+$.

Does the pair $(V^-,V^+)$ alone determine whether this family admits, after $\varepsilon$-dependent time translations and passage to a subsequence, a sharp-interface limit with backward limit $V^-$ that remains nonstationary for arbitrarily negative times? Or can different families of Allen--Cahn connections with the same limiting endpoints give different answers?
\end{pro}

We remark that it was conjectured by T. Ilmanen \cite{Ilmanen} that the approximation by Allen--Cahn solutions \eqref{PAC} should yield the full range of Brakke solutions (of boundaries). 

\subsection{Observations}

\begin{rmk} \label{futurework}
The standard Allen--Cahn equation \eqref{PAC} describes only two phases, and the Brakke flow we construct from it is \emph{cyclic mod $2$} in the sense of White \cite{White09}. Consequently, neither the backward nor the forward limit of this flow can contain a triple junction (with odd multiplicity). Without the mod $2$ condition, the classification of stationary integral $1$-varifolds in $S^2$ with mass less than $4\pi$ by Rupp--Scharrer \cite[Lemma~A.2]{RuppgeodesicnetS2} includes two further possibilities, namely the triple junction network and the regular tetrahedral network. These two examples of networks indicate that the \emph{vector-valued Allen--Cahn equation} can be used to construct weak curve shortening flows, following the work of S\'aez \cite{Saezexistence,Saezflow} in the three-well case. 

More precisely, since the cross and the regular tetrahedral networks divide $S^2$ into four regions, we consider a four-well potential. In a forthcoming paper, we plan to construct flows connecting the cross to the regular tetrahedral network on $S^2$, both for the four-well Allen--Cahn system and for weak mean curvature flow in the Brakke or BV sense. The main difficulty is that much less is known about the multiphase Allen--Cahn system than about the scalar equation. In particular, the convergence theorem of Hutchinson--Tonegawa \cite{HT} does not apply directly to the four-well system.
\end{rmk}

\begin{rmk} \label{staticthenflow}
We expect the limiting Brakke flow to remain equal to the cross until some finite time and then begin to move. Suppose the two curves remain disjoint and embedded in a fixed small ball $B_r$ centered at the crossing and each converges there as a varifold to two perpendicular branches of the cross as $t\to-\infty$. Brakke's inequality and the finite mass of the backward limit give a sequence $t_j\to-\infty$ such that $\int_{\gamma_{t_j}\cap B_r}\kappa^2\,ds\to0$ for each local component $\gamma_{t_j}$. For test vector fields compactly supported in $B_r$, the first variation formula applies separately to the two local components. The Cauchy--Schwarz inequality and the uniform length bound therefore imply that each limiting component is stationary in $B_r$. This contradicts the fact that the two outgoing unit tangents at the corner do not balance. Choi--Seo--Su--Zhao \cite[Lemma~4.5]{CSSZ25} prove a related local obstruction for smooth embedded curve-shortening flows.

Now suppose that the flow moves for all sufficiently negative times and that, at some time $t<0$ when the slice is cyclic mod $2$, the four branches belong to one connected network in the upper hemisphere with boundary points $(1,0,0)$, $(-1,0,0)$, $(0,1,0)$, and $(0,-1,0)$. As noted in Remark~\ref{futurework}, the Brakke flow we construct from the standard Allen--Cahn equation is cyclic mod $2$, so every interior vertex has even degree, counting multiplicity. Figure~\ref{breakcross} illustrates one possible connection. By symmetry, the four boundary vertices have the same degree. Choose a simple path joining $(1,0,0)$ to $(-1,0,0)$ and remove one copy of each of its edges. The remaining graph has exactly two odd-degree vertices, which are antipodal. Since each connected component has an even number of odd-degree vertices, they must lie in the same connected component. Thus we obtain two edge-disjoint paths, counting multiplicity, each joining a pair of antipodal points. Each has length at least $\pi$, so together with their images under the rotation $(x,y,z)\mapsto(-x,y,-z)$ they give a lower bound of $4\pi$ for the total mass. Since this is the mass of the backward limit, monotonicity forces equality at that time and at every earlier time. Thus both paths are great semicircles, and Brakke's inequality implies that the flow was stationary up to that time, contrary to our assumption.

\begin{figure}[htbp]
  \centering
  \includegraphics[width=.9\linewidth]{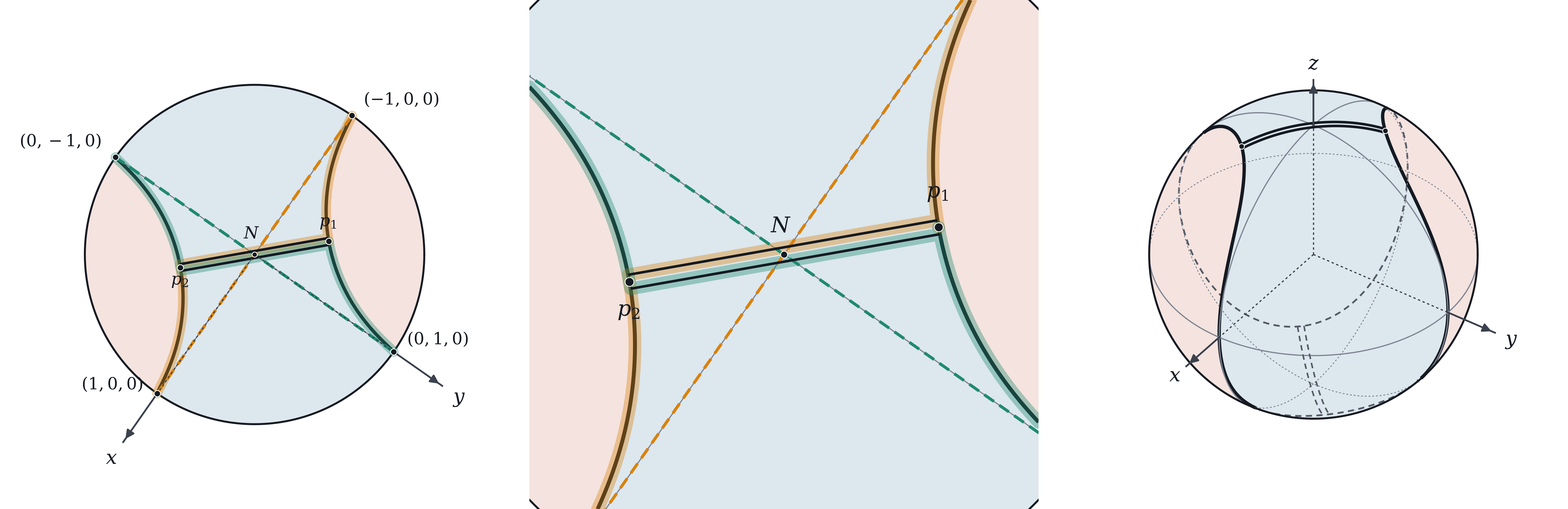}
  \caption{Two curves connected near a crossing}
  \label{breakcross}
\end{figure}
\end{rmk}

In Remark~\ref{breakcross-same}, we discuss the analogous construction in which both crossings are resolved in the same direction.

\begin{rmk} \label{energycomparsion}
Consider an ellipsoid sufficiently close to the round sphere, given by:
\[E(a_1,a_2,a_3) = \{(x_1,x_2,x_3) \in \R^3 \mid a_1x_1^2 + a_2x_2^2 + a_3x_3^2 = 1\}\]
with $a_1<a_2<a_3$ suitably chosen and sufficiently close to $1$. The results of Aiex \cite{Aiex19}, Chodosh--Mantoulidis \cite{ChodoshMantoulidis23}, and Marx-Kuo--Sarnataro--Stryker \cite{marx2024index,marx2026improved} then imply that the $4$-width is realized by $E(a_1,a_2,a_3)\cap\{x_1=0\}$ with multiplicity two, while the $5$-width is realized by $E(a_1,a_2,a_3)\cap\{x_1x_2=0\}$. Motivated by this example, as $a_1,a_2,a_3 \to 1$, we expect that on the round $S^2$,  there exist Allen-Cahn approximations of a multiplicity-$2$ geodesic circle with energy lower than that of the Allen-Cahn approximations of $\Gamma_{\times}$. Although there does not exist a Brakke flow connecting the orthogonal geodesics and a multiplicity-$2$ geodesic because they share the same length, it remains unknown whether there exists an Allen-Cahn flow connecting their respective Allen-Cahn approximations.
\end{rmk}

\subsection*{Acknowledgment}
J.C. acknowledges the support of University of Macau Research Grant MYRG-SRG2026-00039-FSC. J.C. thanks Ao Sun for helpful discussions about this project.

\subsection*{AI Disclosure} 
The authors developed the main ideas, worked out the overall proof strategy, and completed the initial draft before using any LLMs. They subsequently used ChatGPT 6.3 Astra and Claude Opus 5.5 to assist with literature searches, checking the arguments for possible gaps, simplifying proofs, improving the exposition and language, and generating the figures. The authors take full responsibility for the final manuscript.

\section{Preliminaries}

\subsection{Allen--Cahn equations and weak solutions to mean curvature flows} \label{ACminimal}

\begin{defi}
Let $(M^{n},g)$ be a closed Riemannian manifold and denote by $d\mu_g$ its volume measure. We define the \emph{Allen-Cahn energy} on $M$ by:
\[E_{\e}(u):= \int_M \left(\frac{\e}{2} |\nabla_{g} u|^2 + \frac{1}{\e} W(u)\right) d\mu_{g}, \ \ u \in W^{1,2}(M).\]
\end{defi}
Throughout, $W$ is a smooth symmetric double-well potential satisfying the assumptions in Section $2.1$ of \cite{ChenGaspar25}, including quadratic growth and bounded $W^{\prime\prime}$. After modifying $W$ outside $[-1,1]$ if necessary, we assume that $\inf_{s\geq 1}W''(s)>0$. We also assume that $s\mapsto -W'(s)/s$ is strictly decreasing on $(0,1)$, to ensure uniqueness of the positive Dirichlet solutions used below. For example, one may modify $W(t)=\frac14(1-t^2)^2$ outside $[-2,2]$ as described there. We also write $\sigma=\int_{-1}^1\sqrt{W(t)/2}\,dt$, so that $2\sigma$ is the energy of the increasing heteroclinic solution of \eqref{AC} on $\R$, which is unique up to translation.

A direct computation shows that $u \in W^{1,2}(M)$ is a critical point of $E_{\e}$ on a closed manifold $(M^{n},g)$ if and only if $u$ (weakly) solves the \emph{elliptic Allen-Cahn equation} \eqref{AC}.

Consider the symmetric quadratic form $D^2E_\e(u) \colon W^{1,2}(M) \times W^{1,2}(M) \to \R$ given by the second variation of the energy $E_\e$ at $u$, and the associated linear, self-adjoint elliptic operator:
    \[\mathcal{L}_{\e,u}(f) = \Delta f - \frac{W''(u)}{\e^2}f,\]
so that
    \[D^2E_\e(u)(v,w) = -\e \int_M v\mathcal{L}_{\e,u}w \, d\mu_g .\]
We define the \emph{Morse index} and the \emph{nullity} of a solution $u$ of \eqref{AC} (as a critical point of $E_\e$), denoted  $\ind_\e(u)$ and $\text{nul}_{\e}(u)$, as the number of negative eigenvalues and the dimension of the kernel of the linear operator $-\mathcal{L}_{\e,u}$ counted with multiplicity, respectively.

In order to describe the $\e\to 0$ limit of solutions of \eqref{AC} and \eqref{PAC}, we recall the notion of \emph{associated $(n-1)$-varifolds} \cite{PadTonStable,HT}. Given $\e>0$ and a sufficiently regular function $u$ on $M$ (so that almost every level set is a regular hypersurface), we can consider the Radon measure $V_{\e,u}$ on the Grassmann bundle $G_{n-1}(TM)$ of $n$-planes in the tangent spaces of $M$ defined by
    \begin{equation*}
        V_{\e,u}(\phi) = \frac{1}{2}\int_{M\cap \{\nabla u \neq 0\}} \phi(x,T_x\{u=u(x)\})\cdot\left(\frac{\e|\nabla u(x)|^2}{2}+\frac{W(u(x))}{\e}\right)\,d\mu_g(x)
    \end{equation*}
for any continuous function $\phi \in C(G_{n-1}(TM))$ . We write $\mu_{\e,u}=\|V_{\e,u}\|$ for the associated Radon measure on $M$ (the \emph{weight measure} of $V_{\e,u}$). In the case where $\{u_j\}$ are solutions to \eqref{PAC}, with $\e = \e_j \downarrow 0$, we will write ${V_{\e_j,t}=V_{\e_j,u_j(\cdot,t)}}$ and ${\mu_{\e_j,t} := \mu_{\e_j,u_j(\cdot,t)}}$.

\smallskip

We have the following convergence results for solutions to \eqref{AC} and \eqref{PAC} in measure theoretic sense. First, we consider stationary solutions:

\begin{thm*}[\cite{HT,TW,Guaraco}]
Let $(M^{n},g)$ be a closed Riemannian manifold. Let $\{u_j\}$ be a sequence of solutions of \eqref{AC} with $\e=\e_j \downarrow 0$. Suppose that $\sup_j E_{\e_j}(u_j) < \infty$. Then we can find a (not relabeled) subsequence of $u_j$ such that $V_{\e_j}$ converge to a stationary $(n-1)$-varifold $V$ on $M$ such that $\frac{1}{\sigma}V$ is integral. Moreover,
\[\frac{1}{\sigma}\|V\|(M) = \lim_{j \to \infty} \frac{1}{\sigma} \|V_{\e_j}\|(M) = \lim_{j \to \infty}\frac{1}{2\sigma}E_{\e_j}(u_{j}),\]
and $u_{j}$ converges uniformly to $\pm 1$ in compact subsets of $M \setminus \supp \|V\|$.

Furthermore, if $n\geq 2$ and if $\sup_j \ind_{\e_j}(u_j)<\infty$, then $\supp\|V\|$ is a smooth, embedded, minimal hypersurface in $M$ away from a closed set of Hausdorff dimension $\leq (n-8)$.
\end{thm*}

The (possibly singular) minimal hypersurface $\supp\|V\|$ is often called a \emph{limit interface} obtained from $u_j$. Sequences or families of solutions parametrized by $\e$ with limit interface $\Gamma$ are called the \emph{Allen-Cahn approximations} of $\Gamma$. If $n=1$, then $\sigma^{-1}V$ is a stationary integral $1$-varifold. Allard--Almgren \cite{AllardAlmgren} show that it is given by a finite geodesic graph with integer edge multiplicities and balanced tangent vectors at each vertex.

Concerning solutions to \eqref{PAC}, we describe convergence results that yield closely related notions of weak solutions to the mean curvature flow by hypersurfaces. We begin with the works by Ilmanen \cite{Ilmanen} and Tonegawa \cite{T03} (see also \cite{Sato} and \cite{TT}), which describe the limit in terms of \emph{Brakke flows} with integer multiplicity:

\begin{thm*}\label{brakke_flow}
Let $(M^{n},g)$ be a closed Riemannian manifold. Let $\{u_j\}$ be a sequence of solutions to \eqref{PAC} on $M \times [t_0,\infty)$ with $\e=\e_j \downarrow 0$. Suppose that there exist constants $c_0,E_0>0$ such that
\begin{enumerate}
    \item[(a)] $\sup_{M\times [t_0,\infty)}|u_j| \leq c_0$, for all $j$,
    \item[(b)] $E_{\e_j}(u_j(\cdot,t)) \leq E_0$, for all $t\geq t_0$ and all $j$, and
    \item[(c)] $\int_{M\times(t_0,\infty)}\e_j|\partial_t u_j|^2\,d\mu_g\,dt \leq E_0$, for all $j$.
\end{enumerate}
Then, passing to a subsequence (not relabeled), there are Radon measures $\{\mu_t\}_{t\geq t_0}$ such that
\begin{enumerate}
    \item[(i)] $\mu_{\e_j,t} \to \mu_t$  as Radon measures on $M$, and
    \[\frac{1}{2\sigma}\lim_{j \to\infty} E_{\e_j}(u_j(\cdot,t)) = \frac{1}{\sigma}\lim_{j \to \infty}\|\mu_{\e_j,t}\|(M) = \frac{1}{\sigma}\|\mu_t\|(M),\]
    for every $t>t_0$.
    \item[(ii)] For a.e. $t>t_0$, $\mu_t$ is $(n-1)$-rectifiable, and its density is $N(x)\sigma$, for $\mu_t$-a.e. $x \in M$, where $N(x)$ is a nonnegative integer.
    \item[(iii)] $\mu_t$ satisfies the mean curvature flow in the sense of Brakke, namely:
    \[\overline{D}_t \int_M \phi\,d\mu_t \leq \int_M (-\phi)\|H_t\|^2 + \langle\nabla \phi, H_t \rangle \, d\mu_t,\]
    for any $C^2$ function $\phi\geq 0$. Here $\overline{D}_t$ denotes the upper derivative, and $H_t$ is the generalized mean curvature vector of $\mu_t$.
\end{enumerate}
\end{thm*}

By a diagonal sequence argument, we can apply the convergence theorem above to Allen--Cahn flows on $M\times\R$ and obtain a limiting integral Brakke flow $\{\sigma^{-1}\mu_t\}_{t\in\R}$ on $M$. The compactness argument of Takasao--Tonegawa \cite[Proposition~8.4]{TT} also gives, after passing to a further subsequence, $u_j(\cdot,t)\to 2\chi_{M_t}-1$ in $L^1(M)$ for every $t\in\R$, where $M_t$ has finite perimeter and $t\mapsto\chi_{M_t}$ is continuous in $L^1(M)$.

The nodal sets of the Allen--Cahn flows we construct contain fixed points for all time. The following lemma shows that these points remain in the support of the limiting Brakke flow and have Gaussian spacetime density at least one.

\begin{lem} \label{fixpointdensity}
Let $\mathcal M=\{\sigma^{-1}\mu_t\}_{t\in\R}$ be the integral Brakke flow obtained from $u_{\e_j,t}$. Suppose that $u_{\e_j,t}(p)=0$ for some $p\in M$ and every $j$ and $t\in\R$. Then
\[
p\in\operatorname{spt}\mu_t,\qquad \Theta_{\mathcal M}(p,t)\geq1
\]
for every $t\in\R$, where $\Theta_{\mathcal M}$ is the Gaussian spacetime density, as defined in \cite{StuvardTonegawa}.
\end{lem}

\begin{proof}
Fix $t\in\R$. If $p\notin\operatorname{spt}\mu_t$, there exists $R>0$ such that $\mu_t(B_R(p))=0$. Then the kernel integral in \cite[Lemma 4.1(i)]{PP} tends to zero as $s\downarrow t$. For a fixed $s>t$ sufficiently close to $t$, this lemma gives $|u_{\e_j,s}(p)|\geq\alpha>0$ for all sufficiently large $j$, contradicting $u_{\e_j,s}(p)=0$. Hence $p\in\operatorname{spt}\mu_t$ for every $t\in\R$.

The Gaussian density bound follows by the argument in \cite[Corollary 10.7]{WhiteMCFnotes}, which applies on $M$ using the local monotonicity formula discussed in \cite[Remark 2.4]{StuvardTonegawa}.
\end{proof}

\subsection{Previous results} \label{previous result}

We recall the results and techniques about eternal solutions of \eqref{PAC} on closed Riemannian manifolds, following \cite{choimantoulidis22}, \cite{HiesmayrLow}, and our previous work \cite{ChenGaspar23}.

Let $u_\e^{-\infty}$ be a solution of \eqref{AC} on $S^{n}$ with Morse index $I$. Choi-Mantoulidis \cite{choimantoulidis22} proved the existence of ancient gradient flows and uniqueness under integrability conditions. Using their construction and the theory of parabolic PDEs, we obtain a family of gradient flows of $E_\e$,
\begin{align*}
\mathscr S_\e: B_\eta\subset\R^I\to C^2(S^{n}\times\R),
\end{align*}
such that $\mathscr S_\e(a)(\cdot,t)$ converges exponentially to $u_\e^{-\infty}$ as $t\to-\infty$ for every $a\in B_\eta$. For $a=(a_1,\cdots,a_I)$, the linear approximation to $\mathscr S_\e(a)(\cdot,t)$ at $a=0$ is
\[
u_\e^{-\infty}+\sum_{j=1}^I a_j e^{-\lambda_j t}\psi_j,
\]
where $\{\psi_j\}_{j=1}^I$ are $L^2$-orthonormal eigenfunctions of $-\mathcal L_{\e,u_\e^{-\infty}}$ associated to the negative eigenvalues $\{\lambda_j\}_{j=1}^I$. The $L^2$ projection of $\mathscr S_\e(a)(\cdot,0)-u_\e^{-\infty}$ onto their span is exactly $\sum_j a_j\psi_j$, and
\begin{equation}\label{flow_estimate}
\left\|\mathscr S_\e(a)(\cdot,0)-\left(u_\e^{-\infty}+\sum_{j=1}^I a_j\psi_j\right)\right\|_{C^{2,\alpha}(S^{n})}\leq C|a|^2,
\end{equation}
for some $C>0$ depending on $\e$. Choi--Mantoulidis \cite[Theorem~3.3]{choimantoulidis22} give the corresponding weighted estimate for $t\leq0$ and uniqueness in that class.

When $I\geq1$, we choose the first eigenfunction $\psi_1$ of $-\mathcal L_{\e,u_\e^{-\infty}}$ to be positive. For sufficiently small $r>0$, the solutions $\mathscr S_\e(\pm r,0,\ldots,0)$ converge to $\pm1$ as $t\to+\infty$ by the comparison argument of Hiesmayr \cite[Lemma~11]{HiesmayrLow}.

We recall the symmetry argument used in our previous work \cite[Lemma~6]{ChenGaspar23} and extend it to general groups of isometries. Let $G$ be the group of pairs $g=(\rho,\delta)$, where $\rho$ is an isometry of $S^{n}$, $\delta=\pm1$ and $\delta u_\e^{-\infty}\circ\rho=u_\e^{-\infty}$. Since $W''$ is even, the right action $f\cdot g=\delta f\circ\rho$ commutes with $\mathcal L_{\e,u_\e^{-\infty}}$ and preserves each eigenspace. It is an $L^2$ isometry and thus induces a right action on $B_\eta$ given by
\[
\sum_{j=1}^I(a\cdot g)_j\psi_j=\delta\sum_{j=1}^I a_j\psi_j\circ\rho.
\]
Since $W'$ is odd, $\delta\mathscr S_\e(a)(\rho(x),t)$ solves \eqref{PAC}. The action preserves any Sobolev or Hölder norms and commutes with the projection onto the negative eigenspace. Thus the transformed solution satisfies the same estimate with parameter $a\cdot g$, and at $t=0$ its difference from $u_\e^{-\infty}$ has projection $\sum_j(a\cdot g)_j\psi_j$. Uniqueness for $t\leq0$ followed by forward uniqueness gives
\[
\mathscr S_\e(a\cdot g)(x,t)=\delta\mathscr S_\e(a)(\rho(x),t),\qquad t\in\R.
\]
In particular, if $a\cdot g=a$, the flow has the same symmetry as $u_\e^{-\infty}$ under $g$. Moreover, in this case, since $\rho_\# V_{\e,u}=V_{\e,u\circ\rho^{-1}}$ and $V_{\e,-u}=V_{\e,u}$, the associated varifolds and any limiting Brakke flow are invariant under $\rho$.

\subsection{Notation} \label{notation}

We work on the unit round sphere
\[
S^n=\{(x_1,x_2,\cdots,x_{n+1}):x_1^2+x_2^2+\cdots+x_{n+1}^2=1\}.
\]
Let $R_{x_i}$ denote the reflection with respect to the hyperplane $\{x_i=0\}$.

\smallskip

For sufficiently small $\e>0$ and each $q\in S^n$, we let $u_{\e,q}$ be the unique solution of \eqref{AC} which is positive on $S^n \cap \{ \langle x ,q\rangle>0\}$ and which vanishes precisely along the totally geodesic hypersphere $S^n\cap \{\langle x,q\rangle =0\}$. Recall that these solutions are the least energy nonconstant solutions of \eqref{AC} \cite{CGGM}. For the $2$-sphere, we will write $u_{\e,z} = u_{\e,(0,0,1)}$. 

\smallskip

We write 
    \[\Cross = \{x_1x_2=0\} \subset S^n,\]
which is the union of the two orthogonal totally geodesic hyperspheres $\{x_1=0\}$ and $\{x_2=0\}$. There exists $\e_\times=\e_\times(n)>0$ such that, for every $\e \in (0,\e_\times)$, there is a unique solution $u_\e^\times$ of \eqref{AC} defined on $S^n$ that vanishes precisely along $\Gamma_{\times}$, has the same sign as $x_1\cdot x_2$ and is $O(n-1)$-invariant with respect to the last $(n-1)$ coordinates. The construction of such a solution $u_\e^\times$ on $S^n$ follows from minimizing the Allen-Cahn energy in $\{x_1\geq0 ,x_2\geq0\}\cap S^n$ with Dirichlet boundary condition, and by using reflections to extend it to $S^n$ (see \cite[Section 9]{CGGM}). In fact, we can first reflect the Dirichlet solution oddly across $\{x_1=0\}$, and this gives a weak solution on the hemisphere $\{x_2>0\}\cap S^n$, that still has zero boundary values. A second odd reflection across $\{x_2=0\}$ gives a weak solution on all of $S^n$. Both steps preserve the weak equation because $W'$ is odd and the reflections are isometries. The extended solution is bounded, so elliptic regularity gives smoothness, including along the crossing set.

\bigskip

When $n=2$, we set $(x_1,x_2,x_3)=(x,y,z)$ and denote the corresponding reflections by $R_x,R_y,R_z$, respectively. We also define
\[
\varphi_1(x,y,z)=(y,x,z),\qquad
\varphi_2(x,y,z)=(-x,y,-z).
\]

We will consider some special classes of symmetric functions and varifolds in $S^2$. For a function $f: S^2 \to \R$, we say that $f$ \textbf{satisfies symmetry condition (A)} if $f$ is invariant under the map $\varphi_1$, and changes sign under the map $\varphi_2$, i.e.,
$$f(p) = f(\varphi_1(p)) = -f(\varphi_2(p))$$
for all $p \in S^2$. Similarly, for an Allen--Cahn flow $\{u_{\e,t}\}_{t \in \R}$, we say it satisfies \textbf{symmetry condition (A)} if $u_{\e,t}$ satisfies symmetry condition (A) for all time $t$.

For a one-dimensional integral varifold or Brakke flow, we say it \textbf{satisfies symmetry condition (B)} if it is invariant under the isometries $\varphi_1, \varphi_2$. Note that if a sequence of Allen--Cahn flows satisfies symmetry condition (A), then any subsequential limit Brakke flow will satisfy symmetry condition (B).

We will also consider the set $P = \{(1,0,0),(-1,0,0),(0,1,0),(0,-1,0)\}$ of points in $S^2$. Note that $P \subset \{f=0\}$ for any function that satisfies symmetry condition (A).

\subsection{Classification of low-mass stationary integral varifolds}

We have the following classification of stationary integral varifolds in $S^2$ with low mass.

\begin{lem}
\label{lem:low-mass}
Let $T$ be a $1$-dimensional stationary integral varifold in $S^2$ such that its associated $\mathbb Z_2$ chain $[T]$ has $\partial[T]=0$. If $0<|T|\leq4\pi$, then $T$ is either a great circle, with mass $2\pi$, or the sum of two great circles, possibly coincident, with mass $4\pi$.
\end{lem}

\begin{proof}
The density estimate of the first author \cite[Lemma~1]{chen2026allen} gives
\[
\Theta^1(T,p)\leq \frac{|T|}{2\pi}\leq 2
\]
for every $p\in\operatorname{spt}T$. By Allard--Almgren \cite{AllardAlmgren}, $T$ is a geodesic network. Since $\partial[T]=0$, there are no triple junctions. Aiex \cite[Corollary~3.4]{Aiex19} then implies that $T$ is a union of great circles, possibly repeated. The mass bound gives the conclusion.
\end{proof}

Combining Lemma~\ref{lem:low-mass} with the symmetries in (B) gives the following corollary.

\begin{coro} \label{symlowmass}
Let $T$ satisfy the assumptions of Lemma \ref{lem:low-mass} and symmetry condition (B), and $P \subset \operatorname{spt}T$. Then $T$ is $\{z=0\}$ with multiplicity one or two, or $\Gamma_{\times}$.
\end{coro}

\section{A stationary equator and a shrinking sphere of latitude: Proof of Theorem \ref{thm1}}

In this section, we construct eternal solutions of the scalar Allen--Cahn equation whose limiting interfaces are the union of a static equator and a shrinking sphere of latitude in $S^n$. Throughout this section, we let $S^n_+ = \{x_1\geq0\}\cap S^n$.

\subsection{Allen-Cahn approximation of the cross and instability} 

Since $S^n$ has positive Ricci curvature, $u_\e^\times$ is unstable \cite{FarinaSireValdinoci}. We will first show that it has instability directions that correspond to moving one of the equatorial spheres in $\Gamma_{\times}$. Concretely,

\begin{prop} \label{sliding_eigenfunction}
For every $\e\in(0,\e_\times)$, the operator $-\mathcal L_{\e,u_\e^\times}$ has an eigenfunction $\psi_\e^\times$ with $\|\psi_\e^\times\|_{L^2}=1$ and the following properties:
\begin{enumerate}
    \item[(i)] $\psi_\e^\times$ is associated to a negative eigenvalue of $-\mathcal L_{\e,u_\e^\times}$, and hence
        \[D^2E_\e(u_\e^\times)[\psi_\e^\times, \psi_\e^\times] <0.\]
    \item[(ii)] $\psi_\e^\times$ vanishes precisely on $\{x_1=0\}\cap S^n$, and has the following symmetries:
        \begin{itemize}
            \item $\psi_\e^\times$ is invariant under every symmetry in $O(n-1)$ acting on the last $(n-1)$ coordinates of $S^n$;
            \item $\psi_\e^\times$ is even with respect to the reflection $R_{x_2}$;
            \item $\psi_\e^\times$ is odd with respect to the reflection $R_{x_1}$.
        \end{itemize}
    \item[(iii)] the restriction of $\psi_\e^\times$ to $S^n_+$ is a positive first Dirichlet eigenfunction of $-\mathcal L_{\e,u_\e^\times}$ on $S^n_+$.
\end{enumerate}
\end{prop}

The proof uses the following classification of stable Dirichlet solutions on the hemisphere. Shrinking $\e_\times$ if necessary, we assume that $n+\e^{-2}W''(0)<0$ for $0<\e<\e_\times$.

\begin{lem} \label{unstable_hemisphere}
For $0<\e<\e_\times$, the only stable solutions of \eqref{AC} on $S^n_+$ with zero Dirichlet boundary values are the positive minimizer of $E_\e$ in $W^{1,2}_0(S^n_+)$ and its negative.
\end{lem}

\begin{proof}
Following the argument of Castorina--Sanch\'on \cite[Section~2]{CastorinaSanchon}, we first show that any stable solution $u$ is radially symmetric, that is, $u(x)$ depends only on the distance to $e_1=(1,0,\ldots,0) \in S^{n}$. Let $\rho_\theta$ be any one-parameter group of rotations fixing $e_1$. Then $v=\tfrac{d}{d\theta}|_{\theta=0}(u\circ\rho_\theta)$ satisfies $\mathcal L_{\e,u}v=0$ in $S^n_+$ with zero Dirichlet boundary values. By stability, if $v$ were nonzero, it would be a first eigenfunction and hence have a definite sign in the interior. This contradicts $v(e_1)=\tfrac{d}{d\theta}\big|_{\theta=0}u(\rho_\theta e_1) =0$. Thus $u(x)$ can be written as $h(d(x,e_1))$.

To exclude sign changes, we adapt the argument of De Marchis--Ianni--Pacella \cite[proof of Theorem~2.1]{DMIP} to the sphere. If $h$ changes sign, then between an interior zero of $h$ and $\pi/2$, there is a point $a$ with $h'(a)=0$ and $h(a)\ne0$. Differentiating $u$ under rotations in the $(x_1,x_2)$-plane gives, up to sign, $h'(r)x_2/\sin r$, where $r=d(x,e_1)$. This is a nonzero sign-changing Dirichlet eigenfunction with eigenvalue zero on the geodesic ball $B_a(e_1) \subset S^n_+$. This shows that the first Dirichlet eigenvalue on this ball is negative, and contradicts stability on $S^n_+$.

The zero solution is unstable since its first Dirichlet eigenvalue is $n+\e^{-2}W''(0)$. A minimizer exists by the direct method and can be taken nonnegative since $W$ is even. It is therefore positive in the interior by the strong maximum principle. The uniqueness theorem of Brezis--Oswald \cite{BrezisOswald} now gives the conclusion.
\end{proof}

\begin{proof}[Proof of Proposition~\ref{sliding_eigenfunction}]
By Lemma~\ref{unstable_hemisphere}, the restriction of $u_\e^\times$ to $S^n_+$ is an unstable Dirichlet solution. Let $\psi$ be a positive first Dirichlet eigenfunction of $-\mathcal L_{\e,u_\e^\times}$ on $S^n_+$. Since $W''(u_\e^\times)$ is invariant under the $O(n-1)$ action on the last $n-1$ coordinates and under $R_{x_2}$, simplicity of the first eigenvalue gives the same symmetries for $\psi$.

Extend $\psi$ oddly across $\{x_1=0\}$ and normalize the extension $\psi_\e^\times$ to have $L^2(S^n)$ norm one. Thus $\psi_\e^\times\circ R_{x_1}=-\psi_\e^\times$. The extension is a weak eigenfunction of $-\mathcal L_{\e,u_\e^\times}$ with the same negative eigenvalue and is smooth by elliptic regularity.
\end{proof}

\subsection{Construction of the Allen--Cahn flows}

\begin{prop} \label{slidingAC}
For every $\e \in (0,\e_\times)$ there exists an eternal solution $U_\e^\times \in C^\infty(S^n \times \R)$ of \eqref{PAC} with the following properties:
    \begin{enumerate}
        \item[(i)] $U_\e^\times (\cdot, t) \to u_\e^\times$ smoothly as $t \to -\infty$;
        \item[(ii)] the restriction of $U_\e^\times$ to $S^n_+\times \R$ is a Dirichlet solution of \eqref{PAC} that converges smoothly to the unique positive Dirichlet solution of \eqref{AC} in $S^n_+$, as $t \to +\infty$.
        \item[(iii)] $U_\e^\times$ is invariant by the $O(n-1)$ action on the last $(n-1)$ coordinates in $S^n$;
        \item[(iv)] $U_\e^\times$ is odd with respect to $x_1$.
    \end{enumerate}
\end{prop}

\begin{proof}
In the family of Section~\ref{previous result} based at $u_\e^\times$, take $U_\e^\times=\mathscr S_\e(a)$ with $\sum_j a_j\psi_j=r\psi_\e^\times$ for small $r>0$. The construction and the symmetries of $u_\e^\times$ and $\psi_\e^\times$ give (i), (iii) and (iv). We prove (ii) by adapting the comparison argument of Hiesmayr \cite[Lemma~11]{HiesmayrLow} to the hemisphere.

By the Hopf boundary point lemma, $\psi_\e^\times\geq c_\e x_1$ on $S^n_+$ for some $c_\e>0$. The remainder in \eqref{flow_estimate} vanishes on $\partial S^n_+$ and has $C^1$ norm $O_\e(r^2)$. Thus, for sufficiently small $r>0$,
\[
U_\e^\times(\cdot,0)=u_\e^\times+r\psi_\e^\times+O_\e(r^2x_1)\geq u_\e^\times+\tfrac r2\psi_\e^\times=:w.
\]
If $\lambda<0$ is the eigenvalue of $\psi_\e^\times$, then
\[
\Delta w-\e^{-2}W'(w)=-\tfrac r2\lambda\psi_\e^\times+O_\e\bigl(r^2(\psi_\e^\times)^2\bigr)>0
\]
in the interior. The solution $V$ of \eqref{PAC} on $S^n_+$ with initial value $w$ and zero boundary values therefore increases in time and stays below $U_\e^\times\leq1$ by comparison. By parabolic regularity it converges smoothly to a stationary solution $v$.

To see that $v$ is stable, suppose its first Dirichlet eigenvalue is $\mu<0$ with eigenfunction $\phi>0$. Since $V$ increases strictly to $v$, the function $D(t)=\int_{S^n_+}(v-V(\cdot,t))\phi\,d\mu_g$ is positive and decreasing. But integration by parts and uniform convergence give $D'(t)=(-\mu+o(1))D(t)>0$ for large $t$, a contradiction. Since $v\geq w$ and $w$ is positive somewhere, Lemma~\ref{unstable_hemisphere} gives $v>0$ in the interior. By parabolic regularity and energy dissipation, every sequence of times tending to $+\infty$ has a subsequence along which $U_\e^\times$ converges smoothly on $S^n_+$ to a stationary solution at least as large as $v$. By uniqueness this limit is $v$. This proves (ii).
\end{proof}

For the remainder of this section, write $U_\e=U_\e^\times$.

In order to conclude the proof of Theorem \ref{thm1}, we will show that the Brakke flow obtained as the limit interfaces associated to $U_\e$ is given by the union of the static equator $\{x_1=0\}$ and a shrinking hypersphere flowing out of $\{x_2=0\}$. 

\begin{proof}[Proof of Theorem \ref{thm1}]
By Proposition~\ref{slidingAC} and the minimizing constructions of $u_\e^\times$ and $u_{\e,e_1}$, we have
\[
\lim_{t\to+\infty}E_\e(U_\e(\cdot,t))=2\sigma|S^{n-1}|+o(1),\qquad
\lim_{t\to-\infty}E_\e(U_\e(\cdot,t))=4\sigma|S^{n-1}|+o(1)
\]
as $\e\downarrow0$. After a suitable time translation, we may therefore assume that
\[
E_\e(U_\e(\cdot,0))=3\sigma|S^{n-1}|
\]
for all sufficiently small $\e>0$.

By the convergence theorem in Section~\ref{ACminimal}, after passing to a subsequence $\e_i\downarrow0$, the measures $\mu_{\e_i,t}$ converge to $\mu_t$ for every $t\in\R$, where $\sigma^{-1}\mu_t$ is an integral Brakke flow.

Let $E=\{x_1=0\}\cap S^n$. Fix $t$ and set
\[
v_i(x)=\operatorname{sgn}(x_1)|U_{\e_i}(x,t)|.
\]
Since $U_{\e_i}$ vanishes on $E$ and $W$ is even, $v_i\in W^{1,2}(S^n)$ and has the same energy density as $U_{\e_i}(\cdot,t)$. The energy bound gives $v_i\to\operatorname{sgn}(x_1)$ in $L^1(S^n)$. Applying the standard $BV$ argument of Hutchinson--Tonegawa \cite[Section~2.1]{HT} locally to $v_i$, we obtain
\[
\mu_t\geq\sigma\mathcal H^{n-1}\lfloor E.
\]
Since $\sigma^{-1}\mu_t$ is integral for almost every $t$, so is
\[
\Sigma_t=\sigma^{-1}\mu_t-\mathcal H^{n-1}\lfloor E.
\]
For such $t$, the tangent plane of $\mu_t$ at almost every $x\in E$ is $T_xE$. By the perpendicularity theorem of Brakke \cite{Brakke}, $H_t$ is normal to $E$ there, while reflection symmetry makes it tangent to $E$. Thus $H_t=0$ almost everywhere on $E$. Since $E$ is stationary, the first variation of $\Sigma_t$ is $-H_t\,\Sigma_t$. Subtracting the area measure of $E$ in Brakke's inequality therefore gives an integral Brakke flow $\{\Sigma_t\}$.

By part~(i) of the convergence theorem, energy monotonicity and the backward energy limit above,
\[
\|\Sigma_t\|(S^n)=\frac{1}{2\sigma}\lim_{i\to\infty}E_{\e_i}(U_{\e_i}(\cdot,t))-|S^{n-1}|\leq |S^{n-1}|,\qquad
\|\Sigma_0\|(S^n)=\tfrac12|S^{n-1}|.
\]
As in our previous work \cite[proof of Theorem~3]{ChenGaspar23}, every subsequential limit of backward time translations is static. Its mass lies between $\tfrac12|S^{n-1}|$ and $|S^{n-1}|$, so the equality case of the monotonicity formula for its cone gives a multiplicity-one equator. Brakke's local regularity theorem then gives smoothness for all sufficiently negative times. Choi--Mantoulidis \cite[Theorem~1.1]{choimantoulidis22} show that on this interval $\Sigma_t$ is a static equator or a shrinking sphere of latitude.

By comparison with nearby spheres of latitude, we see that $\Sigma_t$ remains supported on the same evolving sphere as long as its radius is positive. For almost every $t$, the multiplicity is constant on the sphere, since the first variation vanishes on tangential vector fields. Brakke's inequality with test function $1$ and the area evolution of the sphere show that this multiplicity can only decrease. By the parity argument of Takasao--Tonegawa \cite[Proposition~8.4]{TT}, as in the first author's work \cite[Lemma~5]{Chen24}, the reduced boundary of $M_t$ agrees, up to $\mathcal H^{n-1}$-null sets, with the odd-multiplicity part of $\sigma^{-1}\mu_t$ for almost every $t$. Thus $\Sigma_t$ cannot be the static equator $E$, since the full flow would then have multiplicity two on $E$ and the limiting phase would be constant, contrary to oddness in $x_1$. If any other sphere disappeared while its radius was still positive, we could take a small ball centered on the sphere at that time and disjoint from $E$. The limiting phase would have opposite signs on the two sides of the sphere just before it disappeared and would be constant in the ball afterwards, contradicting the $L^1$-continuity of $\chi_{M_t}$ in Section~\ref{ACminimal}. For an exceptional time $t$, we apply Brakke's inequality to any nonnegative smooth test function on the intervals $[s,t]$ and $[t,s']$. Letting $s\uparrow t$ and $s'\downarrow t$ through times of multiplicity one, we see that $\Sigma_t$ is the same sphere with multiplicity one. The mass at time zero rules out the static case.

Thus $\operatorname{spt}\Sigma_t=\{\langle x,v\rangle=c(t)\}\cap S^n$ for $t<T$, where $v\in S^n$ and $c\colon(-\infty,T)\to(0,1)$ is continuous and increasing, with $c(t)\to0$ as $t\to-\infty$ and $c(t)\to1$ as $t\uparrow T$. For $t\geq T$, $\Sigma_t=0$. The symmetries in Proposition~\ref{slidingAC} (iii) and (iv) imply that $v$ is fixed by $O(n-1)$ acting on the last $n-1$ coordinates and by $R_{x_1}$, so $v=\pm e_2$. Since the mass at time zero determines $c(0)$ uniquely, all subsequential limits agree up to reflection across $\{x_2=0\}$. Thus, reflecting individual solutions if necessary, we obtain convergence of the whole family.
\end{proof}

\section{Allen--Cahn and Brakke flows from the cross: Proof of Theorem \ref{thm:cross-equator}} \label{flows2}

Throughout this section, we let $n=2$. We use the Allen-Cahn flow to construct new Brakke flows in $S^2$ connecting the cross $\Gamma_{\times}$ to equators.

\subsection{Negative eigenvalue from breaking a cross}

\begin{prop}\label{prop:opposite}
For every $\e\in(0,\e_\times)$, the operator $-\mathcal L_{\e,u_\e^\times}$ has a negative eigenvalue $\lambda$ with a corresponding eigenfunction $\psi$ satisfying symmetry condition (A).
\end{prop}

\begin{proof}
By construction, $u_\e^\times$ is odd in $x$ and $y$, even in $z$, and invariant under interchanging $x$ and $y$. Since $W$ is even, $W''(u_\e^\times)$ is even in each coordinate and invariant under interchanging $x$ and $y$.

Consider the rotations in the $(y,z)$-plane
\[
\rho_\theta(x,y,z)=(x,y\cos\theta-z\sin\theta,y\sin\theta+z\cos\theta)
\]
and set $v=\left.\frac{d}{d\theta}\right|_{\theta=0}(u_\e^\times\circ\rho_\theta)$. Since $\rho_\theta$ is an isometry, $\mathcal L_{\e,u_\e^\times}v=0$. The rotations commute with $R_x$ and satisfy $\rho_\theta\circ R_z=R_z\circ\rho_{-\theta}$. Thus $v$ is odd in both $x$ and $z$, and in particular vanishes on $\{z=0\}$.

Since $u_\e^\times>0$ on $\{x>0,y>0\}$ and vanishes on $\{x>0,y=0\}$, the Hopf boundary point lemma gives $\partial_y u_\e^\times(x,0,z)>0$ for $x>0$. Hence
\begin{equation}\label{v sign}
v(x,0,z)=-z\,\partial_y u_\e^\times(x,0,z)<0\qquad\text{for }x,z>0.
\end{equation}
By oddness in $x$, it follows that $v$ changes sign on the upper hemisphere. Thus zero is a Dirichlet eigenvalue on this hemisphere. It cannot be the first, since every first Dirichlet eigenfunction has a definite sign. Hence the first eigenvalue $\lambda$ is negative.

Let $\psi>0$ be the first Dirichlet eigenfunction corresponding to $\lambda$, normalized by
\[
\int_{\{z>0\}\cap S^2}\psi^2\,d\mathcal H^2=\frac12.
\]
The hemisphere and the operator are invariant under $R_x,R_y,\varphi_1$. Each transformation preserves positivity and the normalization of $\psi$. Simplicity of the first eigenvalue therefore gives
\[
\psi\circ R_x=\psi\circ R_y=\psi\circ\varphi_1=\psi.
\]

Extend $\psi$ oddly across the equator, so that $\psi\circ R_z=-\psi$. Since $\psi$ vanishes on the equator and $W''(u_\e^\times)$ is invariant under $R_z$, this extension is a weak solution of
\[
\mathcal L_{\e,u_\e^\times}(\psi)+\lambda\psi=0
\]
on $S^2$. Elliptic regularity gives $\psi\in C^\infty(S^2)$. The extension has $L^2$ norm one and satisfies symmetry condition (A), since $\varphi_2=R_x\circ R_z$.
\end{proof}

\begin{rmk}
The eigenfunction $\psi$ constructed in the proposition above is positive near $(0,0,1)$ and negative near $(0,0,-1)$. Geometrically, we expect the nodal set of the flow constructed below in the direction of $\psi$ to break at these two crossing points of $\Gamma_{\times}$ in opposite directions, as illustrated in Figure \ref{fig:ac-open-opposite}.
\end{rmk}

\subsection{Symmetric flow }

\begin{prop} \label{negeigenfunction}
For every $\e\in(0,\e_\times)$, there exists a nonstationary eternal solution of \eqref{PAC} on $S^2$ which converges smoothly to $u_\e^\times$ as $t\to-\infty$ and satisfies symmetry condition (A) for every $t\in\R$.
\end{prop}

\begin{proof}
In the family of Section~\ref{previous result} based at $u_\e^\times$, choose $a$ such that $\sum_j a_j\psi_j=r\psi$ for sufficiently small $r>0$. Since both $u_\e^\times$ and $\psi$ satisfy symmetry condition (A), so does $\mathscr S_\e(a)$. The solution is nonstationary since $a\neq0$.
\end{proof}

The forward limit cannot be the constant solution $\pm 1$ to \eqref{AC} since the flow satisfies symmetry condition $(A)$, which forces it to change sign under the map $\varphi_2$. Next we prove that the forward limit must be the Allen-Cahn approximation of $\{z = 0\}$.

\begin{prop} \label{ac_cross_to_eq}
For every $\e\in(0,\e_\times)$, the nonstationary eternal solution $\mathscr S_\e(a)(\cdot,t)$ of \eqref{PAC} on $S^2$ constructed in Proposition \ref{negeigenfunction} converges smoothly to $u_{\e,z}$ as $t\to +\infty$.
\end{prop}

\begin{proof}

By the Hopf boundary point lemma, $\psi/z$ extends to a positive continuous function on the closed upper hemisphere. Hence $\psi\geq c_\e z$ on $\{z>0\}$ for some $c_\e>0$.

Write $u_{\e,t}=\mathscr S_\e(a)(\cdot,t)$ and set $f=u_{\e,0}-u_\e^\times-r\psi$. By \eqref{flow_estimate}, we have the $C^1$ estimate $\|f\|_{C^1(S^2)}\leq C_\e r^2$. Since $u_\e^\times$ is even and $\psi$ is odd in $z$,
\[
u_{\e,0}-u_{\e,0}\circ R_z=2r\psi+f-f\circ R_z.
\]
For $p=(x,y,z)$ with $z>0$, the distance from $p$ to $R_z(p)$ is $2\arcsin z\leq\pi z$. Thus $|f(p)-f(R_z(p))|\leq \pi C_\e r^2z$ and
\[
u_{\e,0}-u_{\e,0}\circ R_z\geq (2rc_\e-\pi C_\e r^2)z>0
\]
for sufficiently small $r>0$. The difference $u_{\e,t}-u_{\e,t}\circ R_z$ satisfies a linear parabolic equation and vanishes on the equator. The maximum principle therefore gives $u_{\e,t}>u_{\e,t}\circ R_z$ on $\{z>0\}$ for all $t\geq0$.

Let $u_\e^{+\infty}$ denote an arbitrary subsequential limit of $u_{\e,t_j}$ as $t_j\to+\infty$. By parabolic regularity, a smoothly convergent subsequence can be extracted from any such sequence. The energy dissipation identity implies that $u_\e^{+\infty}$ solves \eqref{AC}. It satisfies symmetry condition (A), and
\[u_{\e}^{+\infty} \geq u_{\e}^{+\infty} \circ R_z \quad \text{on} \quad \{z > 0\}, \qquad E_\e(u_{\e}^{+\infty}) < E_\e (u_{\e}^{\times}).\]

If $u_{\e}^{+\infty} = u_{\e}^{+\infty} \circ R_z$, then symmetry condition (A) implies $u_{\e}^{+\infty}$ vanishes on $\Gamma_{\times}$. Then the construction of $u_\e^\times$ implies $E_\e(u_\e^\times) \leq E_\e(u_{\e}^{+\infty})$, which is a contradiction.

The strong maximum principle gives $u_{\e}^{+\infty} > u_{\e}^{+\infty} \circ R_z$ on $\{z>0\}$, thus
\[
\int_{S^2}zu_{\e}^{+\infty}\,dA=\int_{\{z>0\}\cap S^2}z(u_{\e}^{+\infty}-u_{\e}^{+\infty}\circ R_z)\,dA>0.
\]

The radially constant extension of $u_\e^{+\infty}$ to $1<|x|<2$ is a stationary solution of $w_t-|x|^2\Delta w=-\e^{-2}W'(w)$ with homogeneous Neumann boundary conditions. The strict reflection inequality above allows us to apply the theorem of Salda\~na--Weth \cite[Theorem~1.2]{SaldanaWeth15}, which gives axial symmetry of $u_\e^{+\infty}$.

Symmetry condition (A) gives $u_\e^{+\infty}(-x,-y,z)=u_\e^{+\infty}(x,y,z)$, and hence
\[
\int_{S^2}xu_\e^{+\infty}\,dA=\int_{S^2}yu_\e^{+\infty}\,dA=0.
\]

By axial symmetry, the nonzero vector $\int_{S^2}(x,y,z)u_\e^{+\infty}\,dA$ lies on the symmetry axis. Thus this axis is the $z$-axis. Symmetry condition (A) now gives $u_\e^{+\infty}\circ R_z=-u_\e^{+\infty}$, so
\[
u_\e^{+\infty}>u_\e^{+\infty}\circ R_z=-u_\e^{+\infty}\qquad\text{on }\{z>0\}\cap S^2.
\]
Therefore $u_\e^{+\infty}>0$ on $\{z>0\}\cap S^2$ and $u_\e^{+\infty}<0$ on $\{z<0\}\cap S^2$, with nodal set $\{z=0\}\cap S^2$. The uniqueness of the positive Dirichlet solution on the hemisphere therefore gives $u_\e^{+\infty}=u_{\e,z}$. Since the sequence $t_j\to+\infty$ was arbitrary, $u_{\e,t}$ converges smoothly to $u_{\e,z}$ as $t\to+\infty$.
\end{proof}

\subsection{Limiting Brakke flow}

We prove that there exists a suitable $(\e \downarrow 0)$-limit Brakke flow associated to the eternal solutions $U_\e = \mathscr{S}_\e(a)$ given by Proposition \ref{ac_cross_to_eq} that connects $\Gamma_{\times}$ to $\{z = 0\}$. This will complete the proof of Theorem \ref{thm:cross-equator}.  

As in the proof of Theorem \ref{thm1}, after a suitable time translation, we may assume that
\begin{equation} \label{energyassumption}
E_\e(U_\e(\cdot,0)) = 2\sigma \cdot \tfrac{3}{2} |S^1| = 2\sigma \cdot 3\pi.
\end{equation}
By Section~\ref{ACminimal}, after passing to a subsequence, we obtain an eternal integral Brakke flow $\Sigma_t=\sigma^{-1}\mu_t$ and $U_\e(\cdot,t)\to2\chi_{M_t}-1$ in $L^1(S^2)$ for every $t$. The normalization \eqref{energyassumption} gives $|\Sigma_0|=3\pi$. By symmetry condition (A), $U_\e$ vanishes on $P$ and has integral zero on $S^2$ at every time. Thus Lemma~\ref{fixpointdensity} gives $P\subset\operatorname{spt}\Sigma_t$, and $|M_t|=\tfrac12|S^2|$ for every $t$.

For almost every $t$, the parity argument of Takasao--Tonegawa \cite[Proposition~8.4]{TT}, as in our previous work \cite[Lemma~3]{ChenGaspar23}, gives
\[
\Theta^1(\Sigma_t,x)\ \text{is}\ 
\begin{cases}
\text{odd} &\text{for }\mathcal H^1\text{-a.e. }x\in\partial^*M_t,\\
\text{even} &\text{for }\|\Sigma_t\|\text{-a.e. }x\notin\partial^*M_t.
\end{cases}
\]
Consequently $\partial[M_t]=[\Sigma_t]$ as mod $2$ flat chains.

Let $t_i\to+\infty$ or $t_i\to-\infty$. As in our previous work \cite[proof of Theorem~3]{ChenGaspar23}, Brakke compactness and monotonicity of the mass give a subsequence of $\{\Sigma_{t_i+s}\}_s$ converging to a static flow associated to a stationary integral varifold $V$. By Lemma~\ref{fixpointdensity} and upper semicontinuity of Gaussian density, $P\subset\operatorname{spt}V$. Moreover, $V$ satisfies symmetry condition (B) and $|V|\leq4\pi$.

For almost every $s\in(-1,0)$, the identity $\partial[M_{t_i+s}]=[\Sigma_{t_i+s}]$ holds for every $i$. By White \cite[Theorem~10.2]{White21}, we can choose such an $s$ and pass to a subsequence so that the varifolds $\Sigma_{t_i+s}$ converge to $V$ with uniformly bounded first variation. Since the perimeter of $M_{t_i+s}$ is bounded by $|\Sigma_{t_i+s}|$, compactness gives a further subsequence for which $\chi_{M_{t_i+s}}\to\chi_{M_\infty}$ in $L^1(S^2)$, with $|M_\infty|=\tfrac12|S^2|$. Since $\partial[\Sigma_{t_i+s}]=0$, White \cite[Theorem~3.3]{White09} gives
\[
[V]=\lim_i[\Sigma_{t_i+s}]=\lim_i\partial[M_{t_i+s}]=\partial[M_\infty].
\]
In particular, $\partial[V]=0$. Also $[V]\ne0$, since otherwise $M_\infty$ would have either zero or full measure. This excludes the equator with multiplicity two. By Corollary~\ref{symlowmass} and $|\Sigma_0|=3\pi$, the forward limit is the equator $\{z=0\}$ and the backward limit is $\Gamma_\times$, both with multiplicity one. This completes the proof of Theorem~\ref{thm:cross-equator}.

\begin{figure}[htbp]
  \centering
  \includegraphics[width=0.75\linewidth]{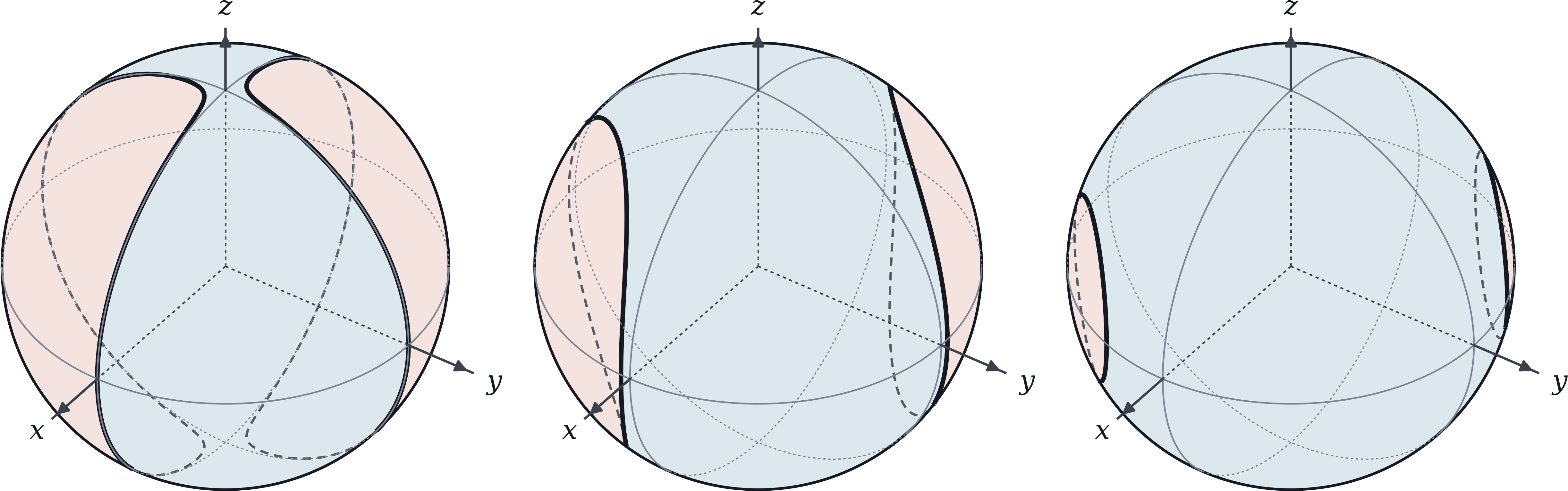}
  \caption{Evolution of the cross with both crossings resolved in the same direction}
  \label{fig:ac-open-same}
\end{figure}

\begin{rmk}[Breaking the cross in the same direction]\label{breakcross-same}
Since $u_\e^\times$ is unstable (for sufficiently small $\e>0$) by the result of Farina--Sire--Valdinoci \cite{FarinaSireValdinoci}, we can also perturb it in the direction of its positive first eigenfunction $\psi_1$. As recalled in Section~\ref{previous result}, the resulting eternal Allen--Cahn flow $\mathscr S_\e(re_1)$ converges to $1$ as $t\to+\infty$ for sufficiently small $r>0$.

Unlike the eigenfunction in Proposition~\ref{prop:opposite}, $\psi_1$ is positive at both poles. It is also even in $z$ by simplicity, so the flow is invariant under $R_z$. We expect that, after suitable time translations, the limiting Brakke flow remains equal to the cross until some finite time and then splits into two curves that shrink to distinct points in finite time, as illustrated in Figure~\ref{fig:ac-open-same}. This is the \emph{static then flow} behavior discussed in Remark~\ref{staticthenflow}.

It would be interesting to relate this limiting flow to the outermost flow generated by the cross. Daniels-Holgate \cite{DHnonuniqueness} constructs non-outermost flows from fattening solutions using the Allen--Cahn approximation.
\end{rmk}

\bibliographystyle{amsalpha}
\bibliography{main}

\end{document}